\documentclass{article}
\usepackage{amsmath}
\usepackage{amssymb}
\usepackage{amsthm}
\usepackage{comment}
\usepackage{xcolor}
\usepackage{chngcntr}
\usepackage[
backend=biber,
sorting=ynt
]{biblatex}
\usepackage{mathtools}
\usepackage{bbm}

\usepackage{todonotes}

\newtheorem*{rep@theorem}{\rep@title}
\newcommand{\newreptheorem}[2]{%
\newenvironment{rep#1}[1]{%
 \def\rep@title{#2 \ref{##1}}%
 \begin{rep@theorem}}%
 {\end{rep@theorem}}}
 
\newtheorem{theorem}{Theorem}[section]
\newreptheorem{theorem}{Theorem}
\newtheorem{lemma}[theorem]{Lemma}
\newtheorem{proposition}[theorem]{Proposition}
\newtheorem{corollary}[theorem]{Corollary}
\newtheorem*{claim}{Claim}
\newtheorem*{subclaim}{Subclaim}
\theoremstyle{definition}
\newtheorem{definition}[theorem]{Definition}

\newreptheorem{corollary}{Corollary}

\newenvironment{claimproof}[1]{\par\noindent\emph{Proof of claim.}\space#1}{\hfill $\dashv$\\ \hspace*{\parindent}}

\renewcommand{\P}{\mathbb{P}}
\renewcommand{\u}{\mathcal{U}}

\newcommand{\M}{\mathbb{M}}

\newcommand{\U}{\mathbb{U}}

\newcommand{\cat}{{}^\frown}
\newcommand{\res}{\upharpoonright}
\newcommand{\decides}{\parallel}
\newcommand{\forces}{\Vdash}

\renewcommand{\l}{\langle}
\renewcommand{\r}{\rangle}

\newcommand{\gen}{\text{Gen}(M,\P)}

\newcommand{\emat}{\equiv^M_{\mathbb{M}}}

\DeclareMathOperator{\fix}{Fix}

\title{Mathias Forcing and Hyperfiniteness}
\author{Ben-Zion Weltsch}
\date{\today}

\begin{document}

\maketitle

\begin{abstract}
     In recent years, Smythe introducted the \emph{equivalence of generics relation}, which measures the complexity of separating generic extensions by distinct generic filters for a particular forcing.
     \emph{Hyperfiniteness} is an important regularity property of Borel equivalence relations.
     Smythe asked which classical forcing notions adding reals yield a hyperfinite relation, motivated by the so-called \emph{union problem}, a classical problem of descriptive set theory.
     In this paper, we prove that Mathias forcing yields a hyperfinite relation.
     Importantly, this is the first non-AI assisted ZFC proof that there is such a hyperfinite relation.
     \iffalse
     Work of Chen, De Bondt, and Smythe has shown that nearly every such notion is hyperfinite, with the sole expection of Random real forcing.
     However, the methods in these works did not settle the case of Mathias forcing.
     \fi
\end{abstract}

\section{Introduction}

Smythe introduced the \emph{equivalence of generics relation} $\equiv^M_\P$ in \cite{smythe}.
Given a countable model $M$ of ZFC and a notion of forcing $\P \in M$, the set of generic filters is naturally a Polish subspace of $2^\P$, and so admits descriptive set-theoretic analysis.
We define the relation $\equiv^M_\P$ on the space of generic filters as
\[ G \equiv^M_\P H \iff M[G] = M[H] \]
This relation is Borel, and indeed countable; that is, the equivalence classes are countable, so $\equiv^M_\P$ is a \emph{CBER}, or countable Borel equivalence relation.
The complexity of this is natural measure of how difficult it is to separate $\P$-generic extensions.
One of the primary programs in the study of this family of relations, put forward by Smythe, is identifying which $\P$ yield a \emph{hyperfinite} (and nonsmooth) relation.
Hyperfiniteness is a widely studied regularity property in the theory of CBERs, being important in descriptive set theory, dynamics, and ergodic theory.

In \cite{dimafilippo}, Calderoni-Sinapova identified Prikry forcing as the first known example of a forcing with a hyperfinite equivalence of generics relation.
Of course, Prikry forcing requires large cardinals, so it was left open if a forcing with a hyperfinite relation could be constructed in ZFC alone.
Concurrently with this work, de Bondt and Smythe have announced AI-assisted/generated ZFC examples of forcings with hyperfinite relations.

In this paper, we present new methods to prove that Mathias forcing also yields a hyperfinite equivalence of generics relation.
To do this, we exploit heavily the fact that Mathias forcing can be factored as first adding a Ramsey ultrafilter, and then diagonalizing that ultrafilter by forcing with Mathias forcing relative to that ultrafilter.
We first show, purely combinatorially, that Mathias forcing relative to a Ramsey ultrafilter yields a hyperfinite relation.
Then, we present the Rudin-Keisler equivalence of $M$-ultrafilters as CBER and identify a large subspace on which this relation is hyperfinite.
Finally, we show that Rudin-Keisler equivalence is hyperfinite on a large subspace, and we are able to reduce the equivalence of generics relation for Mathias forcing to something close to a product of the Ramsey Mathias and restricted Rudin-Keisler relations.
This yields the desired result.

In the second section, we begin with preliminaries on CBERs, ultrafilters, the Rudin-Keisler order, and reprove a result of Pawlikowski-Stadnicki on Mathias reals and $q$-point ultrafilters.
In the third section, we prove the hyperfiniteness of Ramsey Mathias forcing.
In the fourth and final section, we prove the main result that Mathias forcing yields a hyperfinite relation.

\section{Preliminaries}
We begin with some preliminaries on CBERs, ultrafilters, and Mathias forcing.
\subsection{CBERs}
An equivalence relation $E$ on a Polish space $X$ is Borel if it is a Borel subset of $X^2$.
$E$ is said to be \emph{countable} if every $E$-class is countable (we abbreviate countable Borel equivalence relation as CBER).
If $E,F$ are Borel equivalence relations on Polish spaces $X,Y$ respectively and $f : X \to Y$ is a Borel function, we say $f$ is a \emph{reduction} of $E$ to $F$ if $x E y$ iff $f(x) F f(y)$.
If there is such a reduction we write $E \leq_B F$.
If $E \leq_B F \leq_B E$ we write $E \equiv_B F$.

The primary structural property of CBERs we will be interested in is hyperfiniteness.
$E$ is \emph{hyperfinite} if $E$ can be written as the increasing union of a countable chain of Borel equivalence relations with finite classes.
We will use the following important fact:

\begin{proposition}\label{prop: upwards hyperfinite}
    If $F$ is hyperfinite and either $E \leq_B F$, or $E$ is a CBER with $E \subseteq F$, then $E$ is also hyperfinite.
\end{proposition}

The most simple class of nontrivial CBERs are the smooth CBERs.
A CBER $E$ is \emph{smooth} if it reduces to the equality relation on $\mathbb{R}$.
Equivalently, there is a Borel transversal for $E$.
Furthermore, there is a dichotomy below hyperfinite CBERs: if $E \leq_B F$ and $F$ is hyperfinite, then either $E$ is smooth or $E \equiv_B F$.
So in this sense, the class of non-smooth hyperfinite CBERs are the unique successor of the smooth ones in the complexity hierarchy.

The focus of this paper is analysis of forcing via CBERs.
This analysis began with work of Smythe \cite{smythe} and we will briefly summarize the most important relevant part of this paper below.

Given a countable model $M$ of ZFC and a poset $\P \in M$, we can consider the set $2^\P$ of all subsets of $\P$.
This is of course homeomorphic to Cantor space, and the space $\gen$ of $\P$-generic filters over $M$ is a $G_\delta$ subspace of $2^\P$, and hence also a Polish space.
We define the equivalence of generics relation $\equiv^M_\P$ over $\gen$ by setting $G \equiv^M_\P H$ iff $M[G] = M[H]$.
Smythe showed that this relation is a CBER.
For more details, see the first section of \cite{smythe}.

\subsection{Ultrafilters}
Now we will discuss some preliminaries on ultrafilters.
\subsubsection{The Rudin-Keisler Order}
The primary notion of equivalence of ultrafilters is Rudin-Keisler equivalence.
Given two ultrafilters $U,W$ over $\omega$, we say $U \leq_{RK} W$ ($U$ is Rudin-Keisler below $W$) if there is an $A \in W$ and $f : A \to \omega$ such that $B \in U$ iff $f^{-1}[B] \in W$.
In this case we say that $U$ is a \emph{pushforward} of $W$, and in general denote the pushforward of $W$ via $f$ as
\[ f_* W = \{ B \subseteq \omega : f^{-1}[B] \in W \} \]
If $U \leq_{RK} W$ and $W \leq_{RK} U$ then we say $U$ and $W$ are \emph{Rudin-Keisler equivalent}, written $U \equiv_{RK} W$.
It is well-known that $U \equiv_{RK} W$ iff there is an $A \in U$ and injection $f : A \to \omega$ such that $W = f_* U$.

The main structural result about the Rudin-Keisler order we shall need is the following rigidity result.
\begin{proposition}\label{prop: rk rigidity}
    Let $U$ be an ultrafilter over $\omega$ and $f : \omega \to \omega$.
    If $U = f_* U$ then $f(n) = n$ for $U$-almost all $n$.
\end{proposition}
\begin{proof}
    We will go by contrapositive.
    Suppose that $f(n) \neq n$ for $U$-almost all $n$.
    By shrinking the domain of $f$ to another set $A \in U$, we may assume that $f(n) \neq n$ for all $n \in A$.
    Consider the graph $G$ on $A$ where two points $m,n \in A$ are connected iff $f(m) = n$.
    Since $f$ is a function, $G$ cannot have more edges than vertices.
    Also since $f$ now has no fixed point, each connected component of $G$ has at most one cycle.
    So each connected component, hence all of $G$, is three-colorable.

    Since $U$ is an ultrafilter (on $A$, hence on $\omega$), $U$-almost all vertices get the same color.
    Call this set of vertices $B \subseteq A$.
    Then $f^{-1}[B]$ all get a different color, so $f^{-1}[B] \notin U$.
    Hence $f_*U \neq U$.
\end{proof}

We will frequently use Proposition \ref{prop: rk rigidity} relative to a countable model $M$ of set theory.
If $U$ is an ultrafilter over $P(\omega) \cap M$ and $f \in M$, the same proof works, taking $A \in M$, since then the graph and its three-coloring also lie in $M$.
For a function $g$ we write $\mathrm{Fix}(g) = \{ n : g(n) = n\}$.
So if $g \in M$ is a bijection then $g_*U = U$ iff $\mathrm{Fix}(g) \in U$.

We will also analyze a restricted version of the Rudin-Keisler order.
For any countable model $M$ of ZFC, the space $2^{P(\omega) \cap M}$ is homeomorphic to Cantor space with a subbasis of clopen sets $N_A = \{ U \subseteq P(\omega) \cap M : A \in U\}$ for $A \in P(\omega) \cap M$.
Similar to $\gen$, the space of ultrafilters over $P(\omega) \cap M$ is $G_\delta$.
Furthermore, the set $\bigcap_n N^c_{\{n\}}$ is closed.
Intersecting this with the space of ultrafilters, we get the Polish space of nonprincipal $M$-ultrafilters, which we shall denote by $\u$.
We define the following equivalence relation of $\u$:
\[ U \equiv^M_{RK} W \iff \text{ there is a bijection $f \in M$ such that $f_*U = W$} \]
Importantly, this equivalence relation can be construed as the orbit equivalence relation of the group $S^M_\omega$ (the group of permutations of $\omega$ lying in $M$) acting on $\u$ via pushforward.

\subsubsection{Varieties of Ultrafilters}
We will be interested in a few varieties of ultrafilters here.
\begin{definition}
    Let $U$ be a nonprincipal ultrafilter over $\omega$.
    \begin{enumerate}
        \item $U$ is \emph{Ramsey} if for all $n,k \in \omega$ and colorings $f : [\omega]^n \to k$ there is an $f$-homogeneous $H \in U$.
        That is, $f \res [H]^n$ is constant.
        \item $U$ is a \emph{p-point} if whenever $A_n \in U$ for all $n \in \omega$, there is an $A^* \in U$ such that $A^* \subseteq^*  A_n$ for all $n \in \omega$.
        \item $U$ is a \emph{q-point} if whenever $f : \omega \to \omega$ is finite-to-one, there is an $A \in U$ such that $f \res A$ is injective.
    \end{enumerate}
\end{definition}
It is well-known that $U$ is Ramsey iff it is both a $p$-point and a $q$-point.
If $M$ is a countable model of set theory and $U$ is an ultrafilter over $P(\omega) \cap M$, we say $U$ is \emph{$M$-Ramsey} if the above holds for all colorings lying in $M$, and similarly for the other properties.
Furthermore, Ramsey ultrafilters satisfy the following strengthening of $p$-point-ness \cite{lorenz}.
\begin{proposition}\label{prop: strong p-point ramsey}
    If $U$ is a Ramsey ultrafilter and $A_t \in U$ for all $t \in [\omega]^{<\omega}$ then there is an $A^* \in U$ such that $A^* \setminus (\max(t)+1) \subseteq A_t$ for all $t \in [A^*]^{<\omega}$.
\end{proposition}
In the context of the above proposition, we say that $A^*$ \emph{diagonalizes} the $A_t$'s.

\subsection{Mathias Forcing}
Now we turn to the main forcing of interest in this paper.
\begin{definition}
    The \emph{Mathias Forcing} $\M$ consists of pairs $(s,A)$ where $s \subseteq \omega$ is finite and $A \subseteq \omega$ is infinite with $\min(A) > \max(s)$.
    We set $(s,A) \leq (t,B)$ iff $s$ end-extends $t$ (that is, $s \cap \max(t)+1 = t$), $A \subseteq B$, and $s \setminus t \subseteq B \setminus A$.

    For an ultrafilter $U$, the Mathias forcing \emph{relative to $U$}, $\M_U$ is defined the same as $\M$, except for all $(s,A) \in \M_U$ we require $A \in U$.
\end{definition}
If $(s,A) \leq (t,B)$ and $s = t$, we say $(s,A)$ is a \emph{direct extension} of $(t,B)$ and write $(s,A) \leq^* (t,B)$.

Given a generic $G \subseteq \M$ (or $\M_U)$ we introduce a new real (in Baire space):
\[x_G = \bigcup \{s : (s,A) \in G\} \]
Moreover, we can recover $G$ from the generic real:
\[ G = \{ (s,A) \in \M : s \subseteq x_G \subseteq s \cup A\} \]
Thus we can identify generic filters for $\M$ with the corresponding reals, so we will deal only with $x_G$ rather than $G$ itself.
We will also call $x_G$ a \emph{Mathias real}.
In the case that $G$ was generic for $\M_\U$, we will call $x_G$ a \emph{$U$-Mathias real}.

We will now discuss some of the key properties of Mathias forcing.
Proofs of any facts not given can be found either in \cite[Chapter 26]{jech} or \cite[Chapter 26]{lorenz}.
The following is known as the ``pure decision property''.
\begin{lemma}\label{lemma: pure decision}
    Let $\P$ be either $\M$ or $\M_U$ for any Ramsey ultrafilter $U$.
    For any $p \in \P$ and $\varphi$ in the forcing language, there is a $q \leq^* p$ such that either $q \forces \varphi$ or $q \forces \lnot\varphi$.
\end{lemma}

Mathias also proved in \cite{mathias-happyfamilies} a combinatorial characterization of Mathias reals.
\begin{proposition}\label{prop: genericity criterion}
    Let $M \subseteq N$ be models of set theory and $x \in N$ a real.
    Then $x$ is a Mathias real over $M$ iff for all maximal almost disjoint families $\mathcal{A} \in M$, there is an $A \in \mathcal{A}$ such that $x \setminus A$ is finite.

    Furthermore, fix $U \in M$ which is a Ramsey ultrafilter in $M$.
    Then $x$ is a $U$-Mathias real over $M$ iff for all $A \in U$, $x \setminus A$ is finite.
\end{proposition}
This yields the following useful corollary:
\begin{corollary}\label{cor: subreals are generic}
    Suppose $x$ is a Mathias (or $U$-Mathias) real.
    If $y \subseteq x$ is infinite then $y$ is also a Mathias (or $U$-Mathias) real.
\end{corollary}
The following is a well-known decomposition of Mathias forcing, where we first add a Ramsey ultrafilter (with a forcing adding no reals) and then diagonalize that ultrafilter.
\begin{proposition}\label{prop: mathias factoring}
    Let $\dot{U}$ name the ultrafilter introduced by forcing with $P(\omega)/Fin$.
    Then $\M \cong P(\omega)/Fin * \dot{\M}_{\dot{U}}$.
    Moreover, if $x$ is Mathias generic over $M$, then $U_x$ is $M$-Ramsey and $P(\omega)/Fin$-generic over $M$, where
    \[ U_x = \{ A \in P(\omega) \cap M : x \subseteq^* A\} \]
\end{proposition}
In general, given two models of ZFC $M \subseteq N$ and a real $x \in N$, we can define an $M$-filter $U_x$ as above.
Below are some simple related facts that we shall use without mention, often with one of $g$ or $h$ as the identity.
\begin{lemma}\label{lemma: germs}
    Let $x$ be a Mathias real over $M$ and suppose $g,h \in M$ are permutations of $\omega$.
    Then the following are equivalent:
    \begin{enumerate}
        \item $g[x] =^* h[x]$;
        \item $g_* U_x = h_* U_x$;
        \item $\{ n : g(n) = h(n) \} \in U_x$;
        \item $g(n) = h(n)$ for all but finitely many $n \in x$.
    \end{enumerate}
\end{lemma}
\begin{proof}
    (1) implies (2) since $U_{g[x]} = g_*U_x$ and $U_{h[x]} = h_*U_x$, which holds as $g[x] \subseteq^* A$ iff $x \subseteq^* g^{-1}[A]$.
    If (2) holds then $(h^{-1}g)_*U_x = U_x$, so $\mathrm{Fix}(h^{-1}g) \in U_x$ by Proposition \ref{prop: rk rigidity}, which is (3).
    (3) implies (4) since $x \subseteq^* A$ for every $A \in U_x$, and (4) clearly implies (1).
\end{proof}

We will also need the following theorem, which is a special case of a more general theorem of Pawlikowski-Stadnicki \cite{polish-mathias}.
\begin{theorem}\label{thm: polish special case}
    Let $r$ be $\M$-generic over $M$ and let $x \in M[r]$ be any real such that $M[r] \models U_x$ is an ultrafilter.
    Then there is an $f \in M$ such that $U_r = f_*U_x$.
    Moreover, if $U_x$ is an $M$-$q$-point then $f$ may be chosen to be a bijection.
\end{theorem}
\begin{proof}
    First some notation: for any $A \subseteq \omega$ define
    \[ n^-_A = \max(A \cap n) \text{ and } n^+_A = \min(A \setminus (n+1)) \]
    where we use the convention $\max(\emptyset) = 0$.
    So if $n \in A$ then $n^-_A$ and $n^+_A$ are the predecessor and successor of $n$ in $A$.
    The main part of the proof will be proving the following claim.
    \begin{claim}
        Let $p \in \M$ and suppose $p \forces |\dot{x} \cap \dot{r}(i)| \leq i$ for all $i \in \omega$.
        Then there is $(s,A) \leq^* p$ such that
        \[ (s,A) \forces \dot{x} \subseteq^* \bigcup_{n \in \dot{r} \setminus s}[n^-_A,n^+_A) \]
    \end{claim}
    \begin{claimproof}{}
        %Let $p = (s,B_0)$.
        We will divide the proof into two subclaims.
        \begin{subclaim}[1]
            There is $(s,A_1) \leq^*p$ such that for all nonempty $t \in [A_1]^{<\omega}$ there is some $x_t \subseteq \max(t)$ such that
            \[ (s \cat t, A_1 \setminus (\max(t)+1)) \forces \dot{x} \cap \max(t) = x_t \]
        \end{subclaim}
        \begin{claimproof}{}
            We will construct a descending sequence $\l B_i : i \in \omega \r$ of infinite subsets of $\omega$ beginning with $B_0$ as the constraint of $p$.

            Suppose we are given $B_k$, and for each $i \leq k$ set $b_i = \min B_i$.
            Enumerate all the subsets of $\{ b_0, \ldots, b_k\}$ that include $b_k$ as $\{ t_i : i < 2^{k}\}$.
            Using finitely many instances of Lemma \ref{lemma: pure decision} get $C_0 \subseteq B_k \setminus (b_k+1)$ such that 
            \[(s \cat t_0, C_0) \decides \dot{x}\cap b_k\]
            Do the same for each $t_i$, ensuring $C_{i+1} \subseteq C_i$, and in the end let $B_{k+1}$ be the final $C_i$ constructed.

           Finally let $A_1 = \{ b_k : k \in \omega \}$.
            Now if $t \in [A_1]^{<\omega}$ and $\max(t) = b_k$ then $t$ was handled when constructing $B_{k+1}$, and $A_1 \setminus (b_k+1) \subseteq B_{k+1}$ so 
            \[(s \cat t, A_1 \setminus (b_k+1)) \decides \dot{x} \cap \max(t)\]
            So $A_1$ is as desired.
            %\ecp
        \end{claimproof}
        Notice that if $t \in [A_1]^{<\omega}$ and $n \in A_1$ with $n > \max(t)$, then
        \[ (s \cat t \cup \{n\}, A_1 \setminus (n+1)) \forces \dot{r}(|s|+|t|) = n \]
        So by the hypothesis on $p$, this condition forces $|\dot{x} \cap n| \leq |s|+|t|$, and hence
        \[ |x_{t \cup \{n\}}| \leq |s| + |t| \]
        %We now thin out $A_1$ so that the $x_t$'s converge quickly.
        \begin{subclaim}[2]
            There is an infinite $A \subseteq A_1$ in $M$ and finite sets $x^\infty_t \subseteq \omega$ for $t \in [A]^{<\omega}$ such that for all $t \in [A]^{<\omega}$ and all $n \in A$ with $n > \max(t)$:
            \begin{enumerate}
                \item[(a)] $x_{t \cup \{n\}} \cap n^-_A = x^\infty_t \cap n^-_A$, and
                \item[(b)] if $t \neq \emptyset$ then $x^\infty_t \subseteq (\max(t))^+_A$.
            \end{enumerate}
        \end{subclaim}
        \begin{claimproof}{}
            Work in $M$.
            Recall that $2^\omega$ is compact, so every sequence in $2^\omega$ has a convergent subsequence.
            Also, if each $y_n$ has size at most $K$ and $y_n \to y$ in $2^\omega$, then $y$ has size at most $K$ and for each $m$ we have $y_n \cap m = y \cap m$ for all large enough $n$.

            We will construct $a_0 < a_1 < \cdots$ in $A_1$ and a descending sequence $\l C_k : k \in \omega \r$ of infinite subsets of $A_1$ such that $C_{k} \subseteq A_1 \setminus (a_{k-1}+1)$ for $k > 0$, and such that for every $t \subseteq \{ a_i : i < k\}$ the sequence $\l x_{t \cup \{n\}} : n \in C_k \r$ converges.
            We call its limit $x^\infty_t$, and note that $|x^\infty_t| \leq |s| + |t|$.
            To start, choose $C_0 \subseteq A_1$ such that $\l x_{\{n\}} : n \in C_0 \r$ converges.

            Suppose we are given $a_i$ for $i < k$ and $C_k$.
            Choose $a_k \in C_k$ large enough that for all of the (finitely many) $t \subseteq \{a_i : i < k\}$ we have
            \[ \max(x^\infty_t) < a_k \text{ and }  x_{t \cup \{a_k\}} \cap a_{k-1} = x^\infty_t \cap a_{k-1} \]
            This is possible since each $x^\infty_t$ is finite and by convergence.
            Now enumerate the subsets of $\{ a_i : i \leq k\}$ that include $a_k$, and by compactness thin out $C_k \setminus (a_k+1)$ finitely many times to get an infinite $C_{k+1}$ such that $\l x_{t \cup \{n\}} : n \in C_{k+1} \r$ converges for each of these $t$.
            For the remaining $t \subseteq \{ a_i : i < k\}$, the sequence still converges to the same $x^\infty_t$ since $C_{k+1} \subseteq C_k$.

            Let $A = \{ a_k : k \in \omega\}$.
            To check (a), let $n = a_k > \max(t)$, so $t \subseteq \{ a_i : i < k\}$.
            If $k = 0$ then $n^-_A = 0$ and there is nothing to check.
            Otherwise $n^-_A = a_{k-1}$ and (a) holds by choice of $a_k$.
            To check (b), let $\max(t) = a_{k-1}$, so $(\max(t))^+_A = a_k$ and $t \subseteq \{ a_i : i < k\}$.
            Then $\max(x^\infty_t) < a_k$ by choice of $a_k$.
            %\ecp
        \end{claimproof}
        Let $A$ be as in Subclaim $2$.
        Since $A \subseteq A_1$, the conclusion of Subclaim $1$ still holds with $A$ in place of $A_1$.
        Also $(s,A) \leq^* p$.
        We claim that $(s,A)$ is as desired.

        %To see this, let $r$ be any $\M$-generic real with $(s,A)$ in the corresponding generic filter, and let $x$ be the interpretation of $\dot{x}$.
        %So $s \subseteq r \subseteq s \cup A$.
        Enumerate $r \setminus s = \{ r_0 < r_1 < \cdots\}$ and let $t_j = \{ r_i : i < j \}$.
        Then $s \cat t_{j+1} = r \cap (r_j+1)$ and $r \setminus (r_j+1) \subseteq A \setminus (r_j+1)$, so $(s \cat t_{j+1}, A \setminus (r_j+1))$ is in the generic filter.
        By Subclaim $1$ we get
        \[ x \cap r_j = x_{t_{j+1}} \]
        for every $j$.

        Now let $j > 0$ and $k \in x$ with $r_{j-1} \leq k < r_j$.
        Note that $r_{j-1} \leq (r_j)^-_A < r_j$ since $r_{j-1} \in A$.
        There are two cases.
        If $k \geq (r_j)^-_A$ then $k \in [(r_j)^-_A,(r_j)^+_A)$.
        Otherwise $k < (r_j)^-_A$, and applying (a) of Subclaim $2$ with $t = t_j$ and $n = r_j$ we have
        \[ k \in x \cap (r_j)^-_A = x_{t_{j+1}} \cap (r_j)^-_A = x^\infty_{t_j} \cap (r_j)^-_A \]
        So by (b) of Subclaim $2$, $k < (r_{j-1})^+_A$.
        Thus $k \in [(r_{j-1})^-_A, (r_{j-1})^+_A)$.
        In either case $k \in [n^-_A,n^+_A)$ for some $n \in r \setminus s$.
        Since $x \cap r_0$ is finite, this shows
        \[ x \subseteq^* \bigcup_{n \in r \setminus s}[n^-_A,n^+_A) \]
        This finishes the proof of the claim.
        %\ecp
    \end{claimproof}
    Now we will prove the theorem.
    Fix $x \in M[r]$ as in the statement of the theorem.
    By passing to an infinite subsequence of $x$ we may assume that $r(i) \leq x(i)$ for all $i$, and so $|x \cap r(i)| \leq i$.
    This does not change $U_x$ by Lemma \ref{lemma: germs}.
    Fix $p \in \M$ forcing $\dot{x}$ to have this property and that $\dot{U}_x$ is an ultrafilter.
    It suffices to show that the set of conditions $q$ such that $q \forces \dot{U}_r = f_* \dot{U}_x$ for some $f \in M$ is dense below $p$.
    So let $p' \leq p$, and use the claim to get $(s,A) \leq^* p'$ as in the claim.
    Enumerate $A = \{ a_i : i \in \omega\}$ in increasing order.
    Let $B \subseteq A$ be the set of odd-indexed elements of $A$.
    Define $f : \omega \to \omega$ by
    \begin{align*}
        f \res [0,a_2) &\equiv a_1 \\
        f \res [a_{2i},a_{2i+2}) &\equiv a_{2i+1} \text{ for } i > 0
    \end{align*}
    Note that $f \in M$ and $f$ is finite-to-one.
    We will show that $(s,B) \forces \dot{U}_r \subseteq f_* \dot{U}_x$ which will suffice since both are forced to be ultrafilters (and $(s,B) \leq (s,A) \leq p'$).

    To show this, let $r$ be generic with $(s,B)$ in the generic filter, so $r \setminus s \subseteq B$.
    For $n = a_{2i+1} \in B$ we have $n^-_A = a_{2i}$ and $n^+_A = a_{2i+2}$.
    So by definition we have $f \res [n^-_A,n^+_A) \equiv n$.
    Since $(s,B) \leq (s,A)$, the claim gives
    \[ x \subseteq^* \bigcup_{n \in r \setminus s} [n^-_A,n^+_A) \subseteq f^{-1}[r] \]
    Now let $Y \in U_r$, so $Y \in M$ and $r \setminus Y$ is finite.
    Since $f$ is finite-to-one, $f^{-1}[r \setminus Y]$ is finite, so $x \subseteq^* f^{-1}[Y]$.
    That is, $f^{-1}[Y] \in U_x$, so $Y \in f_*U_x$, which is what we wanted.

    To finish, suppose that $U_x$ is a $q$-point.
    Clearly $f$ is finite-to-one, so $f$ is injective on some $D \in U_x$.
    By modifying $f$ on the complement of $D$, we can assume $f$ is a bijection.
\end{proof}

\section{Ramsey Mathias Forcing is Hyperfinite}
Before we can show that the equivalence of generics relation for classical Mathias forcing is hyperfinite, we will show that the relation for Ramsey Mathias forcing is hyperfinite.
We will use this hyperfiniteness result together with Proposition \ref{prop: mathias factoring} in the next section.
We remark that the proof of the next theorem is inspired somewhat by ideas in the proof of Theorem $2.2.2$ of \cite{gitik-kaplan-homogeneityofquotient}.
\begin{theorem}\label{thm: ramsey almost contained}
    Suppose $U$ is Ramsey and $x$ is $\M_U$-generic.
    Suppose $y \in V[x]$ is $\M_U$-generic.
    Then $y \subseteq^* x$.
\end{theorem}
\begin{proof}
    First, by Proposition \ref{prop: genericity criterion}, $y \subseteq^*Z$ for all $Z \in U$.
    Suppose towards a contradiction that $y \setminus x$ is infinite.
    By Corollary \ref{cor: subreals are generic}, we can assume that $x \cap y = \emptyset$ and $|y \cap x(i)| \leq i $ for all $i$.

    %Fix $(s,A)$ forcing that $\dot{y}$ is infinite, $\dot{x} \cap \dot{y} = \emptyset$, $|\dot{y} \cap \dot{x}(i)| \leq i$ for all $i$, and $\dot{y} \subseteq^* Z$ for all $Z \in U$.
    %It suffices to show there is $q \leq (s,A)$ and $Z \in U$ such that $q \forces \dot{y} \cap Z$ is finite.
    It suffices to show there is a dense set of $q$ for which there is $Z \in U$ such that $q \forces \dot{y} \cap Z$ is finite.
    So fix $(s,A) \in \M_U$ and we will find such a $q \leq (s,A)$.
    For every $t \in [A]^{<\omega}$, use finitely many instances of Lemma \ref{lemma: pure decision} to get $A_t \subseteq A$ in $U$ and $y_t \subseteq \omega$ such that
    \[ (s \cat t, A_t) \forces \dot{y} \cap (\max(t)+1) = y_t \]
    By Proposition \ref{prop: strong p-point ramsey}, there is $A^* \subseteq A$ in $U$ such that $A^* \setminus (\max(t)+1) \subseteq A_t$ for all $t \in [A^*]^{<\omega}$.

    For all $t \in [A^*]^{<\omega}$ and $n \in A^* \setminus (\max(t)+1)$ define
    \[ Y^t_n = y_{t \cup \{ n \}} \cap (\max(t),n) \]
    Note that $|Y^t_n| \leq |s \cat t|$.
    Also define
    \[ Y^t_\infty = \{ k \in \omega : \{ n \in A^* : k \in Y^t_n \} \in U \} \]
    Then $Y^t_\infty$ is also finite.
    We make two more definitions:
    \begin{align*}
        C^t_m &= \{ n \in A^* : n > \max(t) \text{ and } Y^t_n \cap m = Y^t_\infty \cap m \} \\
        X_u &= \Big( A^* \cap \bigcap_{t \subseteq u} C^t_{\max(u)} \Big) \setminus (\max(Y^u_\infty) +1)
    \end{align*}
    Then for all $t$ and $m$, we have $C^t_m \in U$ and hence $X_u \in U$ for all $u$.
    Let $B \subseteq A^*$ in $U$ such that $B \setminus (\max(u)+1) \subseteq X_u$ for all $u \in [B]^{<\omega}$.
    The following hold for all nonempty $t \in [B]^{<\omega}$ (recall the notation $n^-_B$ and $n^+_B$ from the proof of Theorem \ref{thm: polish special case}):
    \begin{enumerate}
        \item If $n \in B\setminus(\max(t)+1)$ then $Y^t_n \cap n^-_B = Y^t_\infty \cap n^-_B$.
        \item $Y^t_\infty \subseteq (\max(t))^+_B$, i.e.\ every element of $Y^t_\infty$ is less than the successor of $\max(t)$ in $B$.
    \end{enumerate}
    To see that $1.$ holds, note that $n^-_B \geq \max(t)$ since $\max(t) \in B$, and let $u = t \cup \{ n^-_B \}$, so that $\max(u) = n^-_B$ and $t \subseteq u$.
    Then $n \in B \setminus (n^-_B +1) \subseteq X_u \subseteq C^t_{n^-_B}$, as desired.
    To see that $2.$ holds, notice that $(\max(t))^+_B \in B \setminus(\max(t)+1) \subseteq X_t \subseteq \omega \setminus (\max(Y^t_\infty)+1)$.
    Hence $(\max(t))^+_B > \max(Y^t_\infty)$, as desired.

    Either the set of even or set of odd-indexed elements of $B$ are in $U$; call this set $B^*$.
    So $B^* \subseteq B$, and if $n \in B^*$ then $n^-_B \notin B^*$.
    We claim that $(s,B^*) \forces \dot{y} \cap B^*$ is finite.
    To see this, enumerate $x \setminus s = \{ a_i : i \in \omega \}$.
    We have 
    \[ (s \cat a \res(i+1), A^* \setminus (a_i+1)) \forces \dot{y} \cap (a_i+1) = y_{a \res(i+1)} \]
    Hence $y \cap (a_{i-1},a_i) = Y^{a \res i}_{a_i}$.
    Suppose $k \in y$ with $k > a_0$.
    We will show that $k \notin B^*$.
    Since $k \notin x$, there is $i$ such that $a_{i-1} < k < a_{i}$.
    Let $m = (a_i)^-_{B}$ so $a_{i-1} \leq m < a_i$.

    First suppose $k \geq m$.
    Then $k \in [m,a_i)$.
    But $B \cap [m, a_i) = \{m\} \not\subseteq B^*$, since $a_i \in B^*$.

    On the other hand if $k < m$, then by $1.$ above we have $k \in Y^{a \res i}_{a_i} \cap m = Y^{a \res i}_\infty \cap m$ so $k < (a_{i-1})^+_{B}$ by $2.$
    So $a_{i-1} < k < (a_{i-1})^+_{B}$.
    Hence $k \notin B$.

    In either case, $k \notin B^*$ so $y \cap B^* \subseteq (a_0+1)$, which suffices.
\end{proof}

\begin{corollary}\label{cor: ramsey mathias maximal}
    If $U$ is Ramsey and $x,y$ are $\M_U$-generic, then $V[x] = V[y]$ iff $x \Delta y$ is finite.
\end{corollary}

\begin{corollary}\label{thm: ramsey mathias hyperfinite}
    Let $M$ be a countable model of set theory and suppose $M \models U$ is a Ramsey ultrafilter.
    Then $\equiv^M_{\M_U}$ is hyperfinite.
\end{corollary}
\begin{proof}
    We will define an increasing sequence of $E_n$'s that $\equiv^M_{\M_U}$ will be the union of.
    For $n \in \omega$ and $U$-Mathias reals $x,y$ define $E_n$ by
    \[ x E_n y \iff \forall k \geq n (k \in x \iff k \in y) \]
    Then clearly $E_n \subseteq E_{n+1}$ and $\equiv^M_{\M_U} = \bigcup_n E_n$ by Corollary \ref{cor: ramsey mathias maximal}.
    Furthermore each $E_n$ has finite classes (each class has size $\leq 2^n$) so $\equiv^M_{\M_U}$ is hyperfinite.
\end{proof}

We also have the following proposition which will be key in the next section.
\begin{proposition}\label{prop: mathias real almost equal}
    Let $x,y$ be Mathias reals over $M$.
    Then $M[x] =M[y]$ iff there is a bijection $f \in M$ such that $f[x] =^* y$.
\end{proposition}
\begin{proof}
    $(\Leftarrow)$
    $M[x]$ (and $M[y]$) are closed under finite modifications of their elements.

    $(\Rightarrow)$
    Suppose $M[x] = M[y]$.
    Then by Theorem \ref{thm: polish special case}, there is a bijection $f \in M$ such that $U_y = f_* U_x$.
    Let $z = f[x]$, which is a Mathias real over $M$ by Proposition \ref{prop: genericity criterion}.
    Then $U_z = f_*U_x = U_y$, and since $f \in M$ we have $M[z] = M[x] = M[y]$.
    By Proposition \ref{prop: mathias factoring}, $y$ and $z$ are both $\M_{U_y}$-generic over $M[U_y]$, and $M[U_y][y] = M[y] = M[z] = M[U_y][z]$.
    So by Corollary \ref{cor: ramsey mathias maximal} applied over $M[U_y]$, in which $U_y$ is a Ramsey ultrafilter, $z \Delta y$ is finite, so $z =^* y$.
\end{proof}

\section{Classical Mathias Forcing is Hyperfinite}

In this section we show that $\emat$ is hyperfinite.
We first show that the restriction of $\equiv^M_{RK}$ to a suitable set of ultrafilters containing every $U_x$ is \emph{hypersmooth}, i.e.\ an increasing union of smooth Borel equivalence relations, and hence hyperfinite \cite{djk}.
Using this, we will construct another hyperfinite equivalence relation $R$ on pairs, where each pair is one of these suitable ultrafilters and a real.
Constructing this relation will require first a carefully chosen system of canonical functions $\tau_{U,W}$ witnessing Rudin-Keisler reductions.
Finally, we will reduce $\emat$ to $R$.

Recall that $G$ is the group of permutations of $\omega$ lying in $M$.
For any $\Gamma \leq G$ in $M$ which is countable in $M$, we define
\[ D_\Gamma \coloneq \{ B \in[\omega]^\omega \cap M : \forall \gamma \in \Gamma \text{ either } B \subseteq^* \fix(\gamma) \text{ or } B \cap \gamma[B] \text{ is finite} \} \]
Since $\Gamma \in M$ so is $D_\Gamma$.
Furthermore, $D_\Gamma$ is closed under the action of $\Gamma$ and is closed downwards under $\subseteq^*$.

\begin{lemma}\label{lemma: D gamma open dense}
    The set of all $(s,B) \in \M$ such that $B \in D_\Gamma$ is dense open in $\M$.
\end{lemma}
\begin{proof}
    We work inside of $M$.
    It suffices to show that for all $(s,A) \in \M$ there is (an infinite) $B \subseteq A$ in $D_\Gamma$.
    Enumerate $\Gamma = \{ \gamma_n : n \in \omega \}$ and fix $(s,A) \in \M$.
    We will build a descending sequence of sets $B_n$ for $n \in \omega$.
    Let $B_0 = A$.
    Given $B_n$, if $B_n \cap \fix(\gamma_n)$ is infinite, let $B_{n+1} = B_n \cap \fix(\gamma_n)$.
    If not, then partition $\omega \setminus \fix(\gamma_n)$ into three pieces $P_0,P_1,P_2$ such that $\gamma_n[P_i] \cap P_i = \emptyset$ for each $i < 3$ as in the proof of Proposition \ref{prop: rk rigidity}.
    There is some $i$ such that $B_n \cap P_i$ is infinite, so take $B_{n+1} = B_n \cap P_i$ to be this infinite set.

    Now choose $b_n$ for $n \in \omega$ to be increasing and $b_n \in B_n$.
    Let $B = \{ b_n : n \in \omega \}$.
    Then $B \subseteq A$.
    Now fix $n \in \omega$.
    If $B_n \cap \fix(\gamma_n)$ was infinite, then for all $k > n$ we have $b_k \in \fix(\gamma_n)$ so $B \subseteq^* \fix(\gamma_n)$.
    Otherwise, $\gamma_n[B_{n+1}] \cap B_{n+1} = \emptyset$ by choice of $P_i$.
    So if $\gamma_n(b_k) = b_j$ then we must have either $k \leq n$ or $j \leq n$, hence $B \cap \gamma_n[B]$ is finite.
    So $B \in D_\Gamma$ and $B \subseteq A$, as desired.
\end{proof}
We remark that it immediately follows that for all Mathias reals $x$ over $M$ we have $U_x \cap D_\Gamma \neq \emptyset$.

\begin{lemma}\label{lemma: d gamma rigidity}
    Let $U \in \u$, $B \in U \cap D_\Gamma$, and let $\delta \in \Gamma$.
    If $B \in \delta_* U$ then $\delta_*U = U$.
\end{lemma}
\begin{proof}
    Assume $B \in \delta_* U$.
    Then $\delta^{-1} [B] \in U$ so $B \cap \delta^{-1}[B] \in U$.
    By definition of $D_\Gamma$ we then have $B \subseteq^* \fix(\delta^{-1}) = \fix(\delta)$.
    So $\fix(\delta) \in U$
    %, since $B \in U$ and $U$ is nonprincipal.
    Also, for any $A \in M$ we have $\delta^{-1}[A] \cap \fix(\delta) = A \cap \fix(\delta)$.
    Hence $A \in \delta_* U$ iff $\delta^{-1}[A] \in U$ iff $A \in U$.
\end{proof}
For each $\Gamma \leq G$ in $M$ define
\[ \u_\Gamma = \bigcup_{B \in D_\Gamma} (N_B \cap \u) \]
Then each $\u_\Gamma$ is an open $\Gamma$-invariant subspace of $\u$.
By Lemma \ref{lemma: D gamma open dense}, $\u_\Gamma$ is also dense in $\u$ and $U_x \in \u_\Gamma$ for every Mathias real $x$.
\begin{proposition}\label{prop: u gamma smooth}
    The orbit equivalence relation $E^{\u_\Gamma}_\Gamma$ is smooth.
\end{proposition}
\begin{proof}
    Enumerate $D_\Gamma = \{ B_n : n \in \omega \}$ and $\Gamma = \{ \gamma_n : n \in \omega \}$.
    For all $U \in \u_\Gamma$ let $n(U)$ be the least $n$ such that $B_n  \in \gamma_* U$ for some $\gamma \in \Gamma$.
    This exists since $U \in N_B$ for some $B \in D_\Gamma$.

    We claim there is exactly one $W$ in the $\Gamma$-orbit of $U$ with $B_{n(U)} \in W$.
    Indeed, if $B_{n(U)} \in \gamma_*(U)$ and $B_{n(U)} \in \gamma'_*(U)$ then by Lemma \ref{lemma: d gamma rigidity} applied to $\gamma_*U$ and $\delta = \gamma' \gamma^{-1}$ gives $\gamma_* U = \gamma'_* U$.

    Let $\sigma(U)$ be the unique $W$ in the $\Gamma$-orbit of $U$ with $B_{n(U)} \in W$.
    Note that both $U \mapsto n(U)$ and $\sigma$ are Borel, since $\Gamma$ and $D_\Gamma$ are countable.
    Both only depend on the orbit of $U$ by the previous paragraph.
    Hence $U E^{\u_\Gamma}_\Gamma W$ iff $\sigma(U) = \sigma(W)$, so $E^{\u_\Gamma}_\Gamma $ is smooth.
\end{proof}

For the rest of this section, fix an enumeration $G = \{ g_n : n \in \omega \}$ and for each $n$ let $\Gamma_n$ be the subgroup generated by $\{ g_i : i \in n\}$.
Each $\Gamma_n$ is then in $M$, and countable from the perspective of $M$.
Define
\[ \u^* = \bigcap_{n \in \omega} \u_{\Gamma_n} \]
Since the $\Gamma_n$ increase, the $\u_{\Gamma_n}$ decrease, and each $\u_{\Gamma_n}$ is $\Gamma_n$-invariant.
As every $g \in G$ lies in all but finitely many $\Gamma_n$, $\u^*$ is a $G$-invariant $G_\delta$ subset of $\u$, and it contains every $U_x$.

\begin{lemma}\label{lemma: rk is hf on u*}
    $\equiv^M_{RK} \res \u^*$ is hypersmooth (hence hyperfinite).
\end{lemma}
\begin{proof}
    Let $E_n$ be the orbit equivalence relation of $\Gamma_n$ acting on $\u^*$.
    Then $E_n$ is smooth since $\u^* \subseteq \u_{\Gamma_n}$ is $\Gamma_n$-invariant.
    Furthermore, $\bigcup_n E_n = \equiv^M_{RK} \res \u^*$ since $\u^*$ is $G$-invariant and $G = \bigcup_n \Gamma_n$.
\end{proof}

%We now show that $\emat$ is a skew product of $\equiv^M_{RK} \res \u^*$ with $=^*$, and that skew products of this kind are hyperfinite.
Now we will prove the hyperfiniteness of $\emat$ in a series of claims.
\begin{theorem}
    $\emat$ is hyperfinite.
\end{theorem}
\begin{proof}
    By the previous lemma, $\equiv^M_{RK} \res \u^*$ is hyperfinite, so we fix an increasing sequence of Borel equivalence relations $F_n$ on $\u^*$ with finite classes for $n \in \omega$ such that $\equiv^M_{RK} \res \u^* = \bigcup_n F_n$.
    We write $[U]_{F_n}$ for the $F_n$-class of $U$.

    For the first claim, we choose some very nice witnesses to the equivalences in $\equiv^M_{RK} \res \u^*$.
    \begin{claim}
        There is a Borel map $(U,W) \mapsto \tau_{U,W}$, defined on the pairs $(U,W) \in (\u^*)^2$ with $U \equiv^M_{RK} W$ and taking values in $G$, such that whenever $U \equiv^M_{RK} V \equiv^M_{RK} W$, we have:
        \begin{enumerate}
            \item $(\tau_{U,W})_* U = W$.
            \item $\tau_{U,U} = 1$.
            \item $\tau_{V,W} \circ \tau_{U,V} = \tau_{U,W}$.
        \end{enumerate}
    \end{claim}
    \begin{claimproof}{}
        For $U \equiv^M_{RK} W$ let $\rho_{U,W} = g_k$ where $k$ is least such that $(g_k)_* U = W$.
        Fix a Borel linear order $\lhd$ of $\u^*$, and let $r_n(U)$ be the $\lhd$-least element of the $F_n$-class of $U$, which is well-defined since $F_n$ has finite classes.
        Since $F_n \subseteq \equiv^M_{RK}$, we have $U \equiv^M_{RK} r_n(U)$, so we may define
        \begin{align*}
            &\alpha^U_0 = \rho_{U,r_0(U)} \\
            &\alpha^U_{n+1} = \rho_{r_n(U),r_{n+1}(U)} \circ \alpha^U_n
        \end{align*}
        Notice that $(\alpha^U_n)_* U = r_n(U)$ by induction on $n$.
        Also, $U \mapsto \alpha^U_n$ is Borel for each $n$, since $U \mapsto r_n(U)$ is Borel and the relation $(g_k)_*U = W$ is Borel.

        Now suppose $U F_n W$.
        Then $U F_{n+1} W$ as well, so $r_n(U) = r_n(W)$ and $r_{n+1}(U) = r_{n+1}(W)$.
        Letting $\rho = \rho_{r_n(U),r_{n+1}(U)}$, we get
        \[ (\alpha^W_{n+1})^{-1} \circ \alpha^U_{n+1} = (\alpha^W_n)^{-1} \circ \rho^{-1} \circ \rho \circ \alpha^U_n = (\alpha^W_n)^{-1} \circ \alpha^U_n \]
        So we may take $\tau_{U,W} = (\alpha_n^W)^{-1} \circ \alpha^U_n$ for any $n$ such that $U F_n W$, and this does not depend on the choice of $n$.
        This is Borel since each $F_n$ is Borel.

        For $1.$, if $U F_n W$ then $(\tau_{U,W})_*U = ((\alpha^W_n)^{-1})_* r_n(U) = ((\alpha^W_n)^{-1})_* r_n(W) = W$.
        $2.$ is immediate.
        For $3.$, choose $n$ large enough that $U$, $V$, and $W$ are all $F_n$-related.
        Then
        \[ \tau_{V,W} \circ \tau_{U,V} = (\alpha^W_n)^{-1} \circ \alpha^V_n \circ (\alpha^V_n)^{-1} \circ \alpha^U_n = \tau_{U,W} \]
    \end{claimproof}
    Note that $2.$ and $3.$ give $\tau_{W,U} = (\tau_{U,W})^{-1}$.

    Now we define a hyperfinite CBER which we shall reduce $\emat$ to.
    Define $R$ on $\u^* \times [\omega]^\omega$ by
    \[ (U,a) R (W,b) \iff U \equiv^M_{RK} W \text{ and } \tau_{U,W}[a] =^* b \]
    \begin{claim}
        $R$ is hyperfinite.
    \end{claim}
    \begin{claimproof}{}
        It is clear that $R$ is a CBER.
        For each $W \in \u^*$, define
        \[ S^W_n = \bigcup_{U \in [W]_{F_n}} \tau_{U,W}[n+1] \]
        Then $S_n^W$ is finite, $n+1 \subseteq S_n^W \subseteq S_{n+1}^W$, and $\tau_{U,W}[S^U_n] = S^W_n$ whenever $U F_n W$, by Claim $1$.
        Indeed, if $U F_n W$ then $[U]_{F_n} = [W]_{F_n}$ and $\tau_{U,W}[\tau_{V,U}[n+1]] = \tau_{V,W}[n+1]$ for each $V$ in this class.
        For $n \in \omega$ define
        \[ (U,a) R_n (W,b) \iff U F_n W \text{ and } \tau_{U,W}[a] \Delta b \subseteq S_n^W \]
        We claim that the $R_n$'s witness that $R$ is hyperfinite.

        Each $R_n$ is Borel, and it is reflexive since $\tau_{U,U} = 1$.
        To see that $R_n$ is symmetric, suppose $(U,a) R_n (W,b)$.
        Since $\tau_{W,U} = (\tau_{U,W})^{-1}$ is a bijection,
        \[ \tau_{W,U}[b] \Delta a = \tau_{W,U}[b \Delta \tau_{U,W}[a]] \subseteq \tau_{W,U}[S^W_n] = S^U_n \]
        To see that $R_n$ is transitive, suppose also $(W,b) R_n (V,c)$.
        Then $U F_n V$ and
        \begin{align*}
            \tau_{U,V}[a] \Delta c &\subseteq (\tau_{U,V}[a] \Delta \tau_{W,V}[b]) \cup (\tau_{W,V}[b] \Delta c) \\
            &= \tau_{W,V}[\tau_{U,W}[a] \Delta b] \cup (\tau_{W,V}[b] \Delta c) \\
            &\subseteq \tau_{W,V}[S^W_n] \cup S^V_n = S^V_n
        \end{align*}
        So $R_n$ is an equivalence relation.

        $R_n$ has finite classes, since if $(U,a) R_n (W,b)$ then $W \in [U]_{F_n}$, which is finite, and $b = \tau_{U,W}[a] \Delta D$ for some $D \subseteq S^W_n$, which is finite.
        Also $R_n \subseteq R_{n+1}$, since $F_n \subseteq F_{n+1}$ and $S^W_n \subseteq S^W_{n+1}$.

        Clearly each $R_n \subseteq R$.
        Conversely, suppose $(U,a) R (W,b)$.
        Then $U F_m W$ for some $m$, and $D = \tau_{U,W}[a] \Delta b$ is finite, and so bounded by some $n > m$.
        Then $U F_n W$ and $ n+1 \subseteq S^W_n$, so $(U,a) R_n (W,b)$.
        Hence $R = \bigcup_n R_n$, so $R$ is hyperfinite.
    \end{claimproof}

    Now we show $\emat $ reduces to $R$.
    \begin{claim}
        $\emat \leq_B R$.
    \end{claim}
    \begin{claimproof}{}
        We will show that $x \mapsto (U_x,x)$ is the desired reduction.
        This map is Borel, and $U_x \in \u^*$ for every Mathias real $x$, as noted above.
        So it suffices to show that for Mathias reals $x,y$:
        \[ x \emat y \iff U_x \equiv^M_{RK} U_y \text{ and } \tau_{U_x,U_y}[x] =^* y \]
        Indeed, for $(\Leftarrow)$ we have $\tau_{U_x,U_y} \in G$, so $M[x] = M[y]$ by Proposition \ref{prop: mathias real almost equal}.
        For $(\Rightarrow)$, Proposition \ref{prop: mathias real almost equal} gives $g \in G$ with $g[x] =^* y$.
        Then $g_*U_x = U_{g[x]} = U_y$, so $U_x \equiv^M_{RK} U_y$.
        Also $(\tau_{U_x,U_y})_*U_x = U_y = g_*U_x$ by Claim $1$, so by Lemma \ref{lemma: germs} we have $\tau_{U_x,U_y}[x] =^* g[x] =^* y$.
    \end{claimproof}
    This shows that $\emat$ is hyperfinite by Proposition \ref{prop: upwards hyperfinite}, so we are done.
\end{proof}

\printbibliography

@article{djk,
 ISSN = {00029947},
 URL = {http://www.jstor.org/stable/2154620},
 author = {R. Dougherty and S. Jackson and A. S. Kechris},
 journal = {Transactions of the American Mathematical Society},
 number = {1},
 pages = {193--225},
 publisher = {American Mathematical Society},
 title = {The Structure of Hyperfinite Borel Equivalence Relations},
 urldate = {2026-10-02},
 volume = {341},
 year = {1994}
}

@article{dimafilippo,
author = {Calderoni, Filippo and Sinapova, Dima},
year = {2025},
title = {Forcing, genericity and CBERS},
doi = {10.48550/arXiv.2503.14811}
}

@article{mathias-happyfamilies,
title = {Happy families},
journal = {Annals of Mathematical Logic},
volume = {12},
number = {1},
pages = {59-111},
year = {1977},
issn = {0003-4843},
doi = {https://doi.org/10.1016/0003-4843(77)90006-7},
url = {https://www.sciencedirect.com/science/article/pii/0003484377900067},
author = {A.R.D. Mathias}
}

@article{smythe,
    author = {Iian Smythe},
    title = {Equivalence of Generics},
    journal = {Archive for Mathematical Logic},
    year = {2022},
    volume = {61},
    pages = {795-812}
}

@article{polish-mathias,
    author ={Janusz Pawlikowski and Wojciech Stadnicki} ,
    title = {Mathias forcing and ultrafilters},
    journal = { Archive for Mathematical Logic },
    year = {2016}
}

@book{jech,
  author = {Thomas Jech},
  publisher = {Springer},
  title = {Set Theory},
  year = {2003}
}

@book{lorenz,
  author = {Lorenz J. Halbeisen},
  publisher = {Springer},
  title = {Combinatorial Set Theory},
  year = {2012}
}

@article{gitik-kaplan-homogeneityofquotient,
author = {Gitik, Moti and Kaplan, Eyal},
year = {2019},
title = {Non-homogeneity of quotients of {P}rikry forcings},
journal = {Archive for Mathematical Logic},
volume = {58},
number = {5-6},
pages = {649--710},
doi = {10.1007/s00153-019-00659-w}
}

\end{document}